\documentclass[12pt]{article}

\usepackage[utf8]{inputenc}

\usepackage{amsfonts}
\usepackage{amssymb}
\usepackage{amsmath}
\usepackage{amsthm}
\usepackage[T2A]{fontenc}

\usepackage{amsfonts}
\usepackage{amssymb}
\usepackage{amsmath}
\usepackage{amsthm}
\usepackage[T1]{fontenc}
\usepackage[utf8]{inputenc}
\usepackage{lmodern}
\usepackage{amsmath,amssymb,amsthm}
\usepackage[margin=2.4cm]{geometry}

\newtheorem{theorem}{Theorem}
\newtheorem{lemma}{Lemma}
\newcommand{\Z}{\mathbb{Z}}
\newcommand{\Q}{\mathbb{Q}}
\newcommand{\nn}[1]{\|#1\|}

\newcommand{\half}{\tfrac12}

\begin{document}

\begin{center}
{\Large  Disproof of  the inhomogeneous version of  Littlewood conjecture }

\vskip+0.4cm
Nikolay Moshchevitin
\end{center}

\vskip+1cm

\section{Introduction and the main result}

The famous Littlewood conjecture, formulated around 1930 and still open, asserts that
$$
\liminf_{q\to\infty} q\,\|\alpha_1q\|\,\|\alpha_2q\|=0
$$
(here $||x|| = \min_{a\in \mathbb{Z}} |x-a|$ is the distance to the nearest integer)
for all real $\alpha_1,\alpha_2$. Its inhomogeneous analogue is the statement
\begin{equation}\label{ILC}
\liminf_{|q|\to\infty} |q|\cdot\|\alpha_1q-\eta_1\|\cdot\|\alpha_2q-\eta_2\|=0
\qquad\text{for all }\eta_1,\eta_2\in\mathbb{R}.
\end{equation}
It is known that \eqref{ILC} cannot hold if $1,\alpha_1,\alpha_2$ are linearly dependent
over $\mathbb{Q}$ (see \cite{Shapira} and \cite[Corollary~1]{M2012}; this result follows from  
Khintchine's theorem  on inhomogeneous approximations to one real number \cite[Satz 4]{K}). The natural question
is therefore whether \eqref{ILC} holds for every pair $(\alpha_1,\alpha_2)$ such that
$1,\alpha_1,\alpha_2$ are linearly independent over $\mathbb{Q}$.
This problem has been well known to specialists for a long time. To the best of our
knowledge, however, it was first formulated explicitly in the literature relatively
recently, in the papers of Bugeaud \cite[Question~5]{Bugeaud2009} and
\cite[Problem~24]{Bugeaud2014}. More recently, Chow and Jones \cite[Conjecture~1.3]{CJ}
restated this question as a conjecture, which they call the inhomogeneous Littlewood
conjecture. 

In this direction, in \cite{M2012} it was shown that for every sufficiently regular function $\psi(q)$
increasing to infinity there exist $\alpha_1,\alpha_2$, with $1,\alpha_1,\alpha_2$
linearly independent over $\mathbb{Q}$, such that the set of pairs
$(\eta_1,\eta_2)\in\mathbb{R}^2$ satisfying
$$
\inf_{q\ge 1} q\,\psi(q)\,\|\alpha_1q-\eta_1\|\,\|\alpha_2q-\eta_2\|>0
$$
is $\frac12$-winning in the sense of Schmidt games \cite{Schmidt}; in particular,
it has full Hausdorff dimension (see \cite[Theorem~3]{M2012} and its proof).

\vskip+0.3cm

In the present paper we prove the following result.
The proof of this result was partially motivated by the construction from Schleischitz' paper
\cite{Sch}.

\begin{theorem}\label{T1}
Let $b\ge2$ be an even integer. Consider real numbers 
\begin{equation}\label{alfabet}
\alpha_1=\sum_{k\ge0}b^{-(2k+1)!},\,\,\,\,\,\,\,\,
\alpha_2=\sum_{k\ge1}b^{-(2k)!}
,\,\,\,\,\,\,\,\,
\text{and}\,\,\,\,\,\,\,\,
\eta_1=\frac{1+\alpha_1}2,\,\,\,\,\,\,\,\,\eta_2=\frac{1+\alpha_2}2.
\end{equation}
 Then

\smallskip
\noindent\textup{(i)} the numbers $1,\alpha_1,\alpha_2$ are linearly independent over $\Q$;

\smallskip
\noindent\textup{(ii)} for every integer $q$ one has
$$
\bigl|q-\half\bigr|\cdot\nn{\alpha_1q-\eta_1}\cdot\nn{\alpha_2q-\eta_2}\ \ge\ c_b\ >\ \frac18-\frac1{4b},
\qquad\text{where}\quad c_b=\frac{(b-1)(b^3-b^2-1)}{8\,b^4}.
$$
In particular, $|q|\cdot\nn{\alpha_1q-\eta_1}\cdot\nn{\alpha_2q-\eta_2}$ is at least $c_b$ for every integer $q\ge1$
and at least $\frac23c_b$ for every integer $q\le-1$.
\end{theorem}
 
 The following result  ensures independence of all the  numbers
 $1,\alpha_1,\alpha_2,\eta_1',\eta_2'$.

 \begin{theorem} \label{T2}
Let $b\ge2$ be an even integer, let
$
\alpha_1,
\alpha_2
$
be the same as  in (\ref{alfabet}) and 
$$
\eta_1' =  \frac{1+\alpha_1}2 + \sum_{k\ge1}b^{-2k\cdot(2k)!},\,\,\,\,\,\,\,\,
\eta_2' =  \frac{1+\alpha_2}2+  \sum_{k\ge1}b^{-(2k+1)\cdot(2k+1)!}.
$$
 Then

\smallskip
\noindent\textup{(i)} the numbers $1,\alpha_1,\alpha_2,\eta_1',\eta_2'$ are linearly independent over $\Q$;

\smallskip
\noindent\textup{(ii)} for every integer $q$ one has 
$$
\bigl|q-\half\bigr|\cdot\nn{\alpha_1q-\eta_1'}\cdot\nn{\alpha_2q-\eta_2'}\ \ge\ c_b'\ >\ \frac18-\frac1{4b},
\qquad\text{where}\quad c_b'=\frac{(b-1)(b^3-b^2-3)}{8\,b^4}.
$$
In particular, $|q|\cdot\nn{\alpha_1q-\eta_1'}\cdot\nn{\alpha_2q-\eta_2'}$ is at least $c_b'$ for every integer $q\ge1$
and at least $\frac23c_b'$ for every integer $q\le-1$.
\end{theorem}

 We give a complete proof of Theorem  \ref{T1} in the next section. Theorem \ref{T2} can be proved in a similar way; one only has to  take into account  very good approximability by rationals of numbers $\eta_j'$
 with the same denominators as $\alpha_j$.
 We leave the proof to the readers.
 
 \section{Proof of Theorem 1}
 
 For
  a real number $x$  and  a positive integer $D$ we write
 $
  |x|_D = D\left|\left|\frac{x}{D}\right|\right|.
$
 
 \begin{lemma}  \label{L1}
 Let $E$ and $T$ be positive integers and $D=ET$.
 For integer $a$ and  a real $y$ one has
 $$
|y|_D   \cdot\left|\left|\frac{a}{T}+\frac yD\right|\right|\ \ge\ |y|_E \Bigl(\left|\left|\frac{a}{T} \right|\right|-
\frac {|y|_E}{D}\Bigr).
$$
\end{lemma}

\begin{proof}
We need to prove the inequality
\begin{equation}\label{r1}
ET\left|\left|\frac{y}{ET}\right|\right|
\cdot\left|\left|\frac{a}{T}+\frac yD\right|\right|\ \ge\
E\left|\left|\frac{y}{E}\right|\right|\Bigl(\left|\left|\frac{a}{T}\right|\right|
-\frac{1}{T}\left|\left|\frac{y}{E}\right|\right|\Bigr).
\end{equation}
Both sides of (\ref{r1}) are $D$-periodic in $y$ and do not change under
$(a,y)\mapsto(-a,-y)$. Hence it is enough to consider the values of $y$ of the form
$$
y = Dy_1 = ETy_1,\qquad\text{where}\qquad 0\le y_1\le\frac12 .
$$
For such $y$ inequality (\ref{r1}) becomes
\begin{equation}\label{r2}
y_1\left|\left|\frac{a}{T}+y_1\right|\right|\ \ge\
z_1\Bigl(\left|\left|\frac{a}{T}\right|\right|-z_1\Bigr),
\qquad\text{where}\qquad z_1=\frac1T\left|\left|Ty_1\right|\right|.
\end{equation}
We use three simple facts. First,
\begin{equation}\label{p1}
0\le z_1\le y_1,
\end{equation}
 as
$\left|\left|Ty_1\right|\right|\le Ty_1$.
Second, 
by the triangle inequality we have
\begin{equation}\label{p3}
\left|\left|\frac{a}{T}\right|\right|\ \le\ \theta+y_1,\,\,\,\,\,\text{where}\,\,\,\,\, \theta=\left|\left|\frac{a}{T}+y_1\right|\right|.
\end{equation}
 Third, 
if $n$ is the integer nearest to $\frac aT+y_1$, then
\begin{equation}\label{p2}
\theta=
\left|\left|\frac{a}{T}+y_1\right|\right|
=\frac1T\,\bigl|a-nT+Ty_1\bigr|\ \ge\ \frac1T\left|\left|Ty_1\right|\right| = z_1 ,
\end{equation}
because $a-nT\in\mathbb{Z}$.
  By  (\ref{p3}) we have
$$
y_1\left|\left|\frac{a}{T}+y_1\right|\right| -
z_1\Bigl(\left|\left|\frac{a}{T}\right|\right|-z_1\Bigr) =
y_1\theta-z_1\Bigl(\left|\left|\frac{a}{T}\right|\right|-z_1\Bigr)
\ \ge\ y_1\theta-z_1\bigl(\theta+y_1-z_1\bigr)
=(y_1-z_1)(\theta-z_1),
$$
and this is nonnegative by  (\ref{p1}) and (\ref{p2}). This proves (\ref{r2}).
\end{proof}

Our proof is based on the analysis of rational approximations to $\alpha_j$  produced by
series (\ref{alfabet}). Put 
\begin{equation}\label{Dl}
D_{-1}=D_0=1,\,\,\,\,\,\, D_j=b^{j!}  
\,\,\,\,\,\,\,\text{and}\,\,\,\,\,\,
\lambda_j=\frac{D_{j-1}D_{j-2}}{D_j} \,\,\text{ for }\,\,\,j\ge1,
\end{equation}
so
$$\alpha_1=\sum_{j\ \mathrm{odd}, \, j \ge 1}\frac{1}{D_j}\,\,\,\,\,\,\,
\text{and}\,\,\,\,\,\,\,
\alpha_2=\sum_{j\ \mathrm{even},\,j\ge2}\frac{1}{D_j}.
$$  
We use  two properties of numbers (\ref{Dl}). Because number $b$ is even, we have the divisibility property
\begin{equation}\label{D}
2 D_{j-2} \, | \, \frac{D_{j}}{D_{j-1}},\,\,\,\,\,\, j \ge 1.
\end{equation}
For numbers $\lambda_j$
we obviously have inequalities
\begin{equation}\label{l}
\lambda_1= \lambda_2 = \frac{1}{b},\,\,\,\,\,\,  \lambda_j \le b^{-j}\,\,\,\text{for}\,\,\, j \ge 3.
\end{equation}
We consider approximations
\begin{equation}\label{xi}
\xi_{-1}=\xi_0=0,\,\,\,\,\,\,\,\xi_j=\xi_{j-2}+\frac{1}{D_j},\,\,\,j\ge1,
\end{equation}
so
 $$
 \xi_j\to\alpha_1\,\,\,\,\text{as}\,\,\,\,j\to\infty \,\,\,\text{through odd values}
 $$
 and 
  $$\xi_j\to\alpha_2\,\,\,\,\text{as}\,\,\,\,j\to\infty \,\,\,\text{through even values}.
 $$
For a half-integer  $y\in\half+\Z$ we consider the values 
 \begin{equation}\label{pj}
  \qquad x_j=\left|\left|\xi_jy-\half\right|\right|,\,\, j\ge-1 \,\,\,\,\,\,\,\,\,\, \text{and}
 \,\,\,\,\,\,\,\,\,\,
P_j= |y|_{D_j}
\,x_j\,x_{j-1} =
|y|_{D_j}
\cdot
\left|\left|\xi_jy-\half\right|\right|
\cdot
\left|\left|\xi_{j-1}y-\half\right|\right|
,\,\, j\ge0.
\end{equation}

 \begin{lemma}  \label{L2}
 For every $j\ge-1$ the number $m_j=2D_j(\xi_jy-\half)$ is an odd integer; hence 
 \begin{equation}\label{ll1}
 x_j
 \ge\frac1{2D_j}.
 \end{equation}
\end{lemma}

\begin{proof}
Notice that 
$m_j=D_j\xi_j\cdot2y-D_j$, and $2y$ is an odd integer. For $ j =-1,0$ we have $m_j=-1$.
For $j\ge1$ the number $D_j$ is even, and 
$$
D_j\xi_j=\sum_{ 1\le l\le j: \,  l\equiv j\pmod 2} \frac{D_j}{D_l} = 1+ \sum_{ 1\le l< j: \,  l\equiv j\pmod 2} \frac{D_j}{D_l}
$$  
 is odd by (\ref{D}),  number $2y$ is odd also, and so for any integer $n$ we conclude that  $m_j-2D_jn\neq 0$.  Now
 $$
  x_j =\left|\left| \frac{m_j}{2D_j}\right|\right| \ge \frac{1}{2D_j},
 $$
and  (\ref{ll1}) is proven.
 \end{proof}

  \begin{lemma}  \label{L3}
 For every $j\ge 1$  one has
 \begin{equation}\label{ll3}
P_j\ge(1-\lambda_j)P_{j-1}.
 \end{equation}
\end{lemma}

\begin{proof}
 We apply Lemma \ref{L1} with parameters
 $$
 E=D_{j-1},\,\,\, \, T=\frac{D_j}{D_{j-1}},\,\,\,\, D=D_j,\,\,\,\, 
a = T\left(\xi_{j-2}y-\half\right)   =\frac{T m_{j-2}}{2D_{j-2}}\in \mathbb{Z}. 
 $$
 Notice that  by (\ref{xi}) we get 
 $$
 \frac{a}{T} =  \xi_{j-2}y-\half,\,\,\,\,
  \frac{a}{T}  +\frac{y}{D} =    \xi_{j}y-\half.
 $$
 So Lemma  \ref{L1} gives
$$
|y|_{D_j} \, x_j\ 
=
|y|_{D_j} \, \left|\left| 
 \frac{a}{T}  +\frac{y}{D}
 \right|\right|
 \ge\ 
 |y|_{D_{j-1}} \, \left( \left|\left| 
 \frac{a}{T} 
 \right|\right| -
 \frac{|y|_{D_{j-1}}}{D_j}
 \right) =
  |y|_{D_{j-1}}\Bigl(x_{j-2}-\frac{|y|_{D_{j-1}}}{D_j}\Bigr).
$$
Now we use  inequality 
$ |y|_{D_{j-1}}\le \frac{D_{j-1}}{2}$ and then Lemma \ref{L2},
and continue with 
$$
|y|_{D_j}x_j\ \ge\ |y|_{D_{j-1}}\Bigl(x_{j-2}-\frac{D_{j-1}}{2D_j}\Bigr)
\ \ge\ |y|_{D_{j-1}}\Bigl(x_{j-2}-\frac{x_{j-2}\,D_{j-2}D_{j-1}}{D_j}\Bigr)
=|y|_{D_{j-1}}\,x_{j-2}\,(1-\lambda_j).  
$$
Inequality (\ref{ll3}) follows from the last inequality and definition of $P_j$ from (\ref{pj}).
 \end{proof}

Now we are ready to prove Theorem \ref{T1}. First of all observe that $P_0=\frac18$
and
\begin{equation}\label{limi}
P_j\ \ge\ \frac18\prod_{l=1}^{j}(1-\lambda_l)\ \ge\ \frac18\Bigl(1-\frac1b\Bigr)^{2}\Bigl(1-\sum_{l\ge3}b^{-l}\Bigr)
=\frac18\cdot\frac{(b-1)^2}{b^2}\cdot\frac{b^3-b^2-1}{b^2(b-1)}=c_b,
\end{equation}
by Lemma \ref{L3}, (\ref{l}). and inequality $\prod_l (1-\lambda_l) \ge 1 - \sum_l \lambda_l$.
 
  When $j\to \infty$  of the two indices $j$, $j-1$ one is odd and one is even, so
  for any half-integer $y$ one has
$$x_jx_{j-1}\to\nn{\alpha_1y-\half}\cdot\nn{\alpha_2y-\half}.$$
 Hence, by (\ref{limi}) we get
$$
|y|\cdot\nn{\alpha_1y-\half}\cdot\nn{\alpha_2y-\half}=\lim_{j\to\infty}P_j\ \ge\ c_b ,
$$
since $ |y|_{D_j} = |y|$ as soon as $D_j \ge 2|y|$.
Now if $y=q-\half$ with an integer $q$ we have 
$$
\alpha_iy-\half=\alpha_iq-\eta_i,\,\,\, i =1,2,
$$
where $\eta_i $ are defined in (\ref{alfabet}), 
 and this is just (ii).

 Linear independence (property (i)) can be proven by a standard argument.
Assume
 $$k_0+k_1\alpha_1+k_2\alpha_2=0
 , \,\,\,\,\, k_0,k_1,k_2 \in \mathbb{Z}.
 $$
  Put 
  $$
  \varepsilon_l=k_1\,\,\,\text{ for odd}\,\,\, l;\,\,\,\,\,\,\,\,\,\, 
\varepsilon_l=k_2\,\,\,\text{ for even} \, l.
$$ 
Then
 $$
 k_0+\sum_{l\ge1}\varepsilon_l/D_l=0.
 $$
  For $j\ge1$ the number
$$
R_j=D_j\sum_{l>j}\frac{\varepsilon_l}{D_l}=-D_j\Bigl(k_0+\sum_{l=1}^{j}\frac{\varepsilon_l}{D_l}\Bigr)
$$
is an integer, and $|R_j|\le\max(|k_1|,|k_2|)\cdot2D_j/D_{j+1}\to0$ as $j\to\infty$ (recall that $D_{l+1}\ge2D_l$ and $D_j/D_{j+1}=b^{-j\cdot j!}$). Hence $R_j=0$ for all large $j$.
For such $j$ we get 
$$0
=R_j-\frac{D_j}{D_{j+1}}R_{j+1}=\varepsilon_{j+1}\frac{D_j}{D_{j+1}},
$$ so $\varepsilon_{j+1}=0$.
Thus $k_1=k_2=0$, and then $k_0=0$.

 \section{Concluding remark}

Let $\alpha_1,\alpha_2,\eta_1,\eta_2$ be arbitrary real numbers such that $\alpha_1$ is irrational and $\eta_1$ is not
of the form $m\alpha_1+n$ with integers $m,n$. By Minkowski's theorem (see \cite{C}, Chapter~III, Theorem~II) there are infinitely many integers $q$
such that 
$$
|q|\cdot\nn{\alpha_1q-\eta_1}\le\frac14.
$$
 As $\nn{\alpha_2q-\eta_2}\le\half$ for every $q$, we get
$$
\liminf_{|q|\to\infty}\ |q|\cdot\nn{\alpha_1q-\eta_1}\cdot\nn{\alpha_2q-\eta_2}\ \le\ \frac18 .
$$
On the other hand, for the numbers from the Theorems \ref{T1}, \ref{T2} this lower limit is at least $c_b, c_b' >\frac18-\frac1{4b}$. Thus the supremum of the lower limit over all such $\alpha_1,\alpha_2,\eta_1,\eta_2$ is equal to $\frac18$,
and it remains equal to $\frac18$ if $1,\alpha_1,\alpha_2$ are required to be linearly independent over $\Q$.

\vskip+0.3cm
{\bf Acknowledgements.} 
The research is supported by   the Austrian Science Fund (FWF), Forschungsprojekt PAT1961524.

\vskip+0.3cm
{\bf AI declaration.}   This article is prepared in the process of  conversation with  
Claude Anthropic, version Fable 5.2.

\end{document}